\documentclass[english]{article}
\usepackage[T1]{fontenc}
\usepackage{geometry}
\usepackage{graphicx}
\usepackage{amsthm}
\usepackage{amsmath}
\usepackage{amssymb,mathtools}
\usepackage{amsfonts}
\usepackage{authblk}

\usepackage{enumitem}
\usepackage{hyperref}
\usepackage[capitalize]{cleveref}
\newtheorem{theorem}{Theorem}
\newtheorem{lemma}{Lemma}
\newtheorem{observation}{Observation}
\newtheorem{corollary}{Corollary}
\newtheorem{proposition}{Proposition}

\theoremstyle{definition}
\newtheorem{definition}{Definition}

\newcommand{\mf}{\mathfrak{m}}

\newcommand{\R}{\mathbb{R}}
\newcommand{\Rp}{\R_{\ge 0}}
\newcommand{\Rpp}{\R_{> 0}}
\newcommand{\cP}{\mathcal{P}}
\newcommand{\cD}{\mathcal{D}}
\newcommand{\cPp}{\mathcal{P}_{> 0}}
\newcommand{\cDp}{\mathcal{D}_{> 0}}
\newcommand{\tv}{\bar p}
\newcommand{\0}{\mathbf{0}}
\newcommand{\1}{\mathbf{1}}
\newcommand{\cp}{^\mathrm{cp}}

\newcommand{\SLC}{\mathrm{SLC}}
\newcommand{\Nw}{\mathcal{N}^{-\infty}}
\newcommand{\mA}{\mathbf{A}}
\newcommand{\mD}{\mathbf{D}}
\newcommand{\Ppath}{s}

\hypersetup{pdftitle={Markov Decision Processes Have Exponential Straight Line Complexity},
            pdfauthor={Matthias Kaul, L\'aszl\'o A. V\'egh}}

\title{Markov Decision Processes Have Exponential Straight Line Complexity}
\author{Matthias Kaul}
\author{L\'aszl\'o A. V\'egh}

\affil{Hertz Chair for Algorithms and Optimization, University of Bonn, Germany}
\date{}

\begin{document}
	
	\maketitle
	\begin{abstract}
		We show that the straight line complexity of the linear programming formulation of Markov Decision Processes  can be exponentially large if the discount factor is part of the input. Consequently, these problems cannot be  solved in strongly polynomial time by directly applying any path following interior point method with a self-concordant barrier. Our construction is a modification of the exponential straight line complexity example by Allamigeon, Benchimol, Gaubert, and Joswig (SIAM Journal on Applied Algebra and Geometry, 2018). We also give a simple direct proof of their bound. 
	\end{abstract}
	
	\section{Introduction}
	A Markov Decision Process (MDP) is a fundamental model of sequential stochastic decision making and is widely used in reinforcement learning. 
	It dates back to the works of Shapley \cite{shapley1953stochastic} and Bellman \cite{bellman1957dynamic,bellman1957markovian} in the 1950s. We refer the reader to the books \cite{puterman1994markov,sutton2018reinforcement} for background, applications, and references.

	The discrete version of the model can be described by a finite set $\Sigma$ of states, and finite sets of actions $\{A_\sigma\}_{\sigma\in \Sigma}$. We write $A$ for the set of all actions, i.e., $A=\bigcup_\sigma A_\sigma$. For each action $a\in A_\sigma$, we are given a cost $c(a)\in \mathbb{R}$ and a probability distribution $p_a\,:\, \Sigma\to  \Rp$ such that $\sum_{\sigma'\in \Sigma}p_a(\sigma')= 1$ representing transition probabilities from state $\sigma$ to $\sigma'$ when taking action $a$.
	In a \emph{Deterministic Markov Decision Process (DMDP)}, each action transitions to a single state with probability 1. Thus, it can be represented by a directed graph with actions corresponding to arcs.

	A \emph{stationary policy} $\pi\,:\, \Sigma\to A$ selects an action $\pi(\sigma)\in A_\sigma$ for each state. Following $\pi$ means that 
	at each time step $t=1,2,\ldots$ we transition according to the probabilities $p_a(\sigma')$ from the current state $\sigma$; we start from a given $\sigma_0\in\Sigma$. Thus, fixing a policy yields a Markov chain, and a standard goal is to find a policy that minimizes the total expected discounted cost starting from some state $\sigma_0\in\Sigma$ with respect to a fixed discount factor $\gamma < 1$. This is defined as 
	\[
	v_\sigma=\mathbb{E}\left(\sum_{t=1}^\infty \gamma^{t-1} c(\rho(\pi,t))\right)\, ,
	\]
	 where $\rho(\pi,t)$ is the action taken in step $t$ following policy $\pi$ when starting from state $\sigma$. 
	 Two classical algorithmic approaches to compute an optimal policy are \emph{value iteration} originating from the works of \cite{shapley1953stochastic,bellman1957dynamic}, and \emph{policy iteration}, introduced by Howard in his book \cite{howard1960dynamic}. Value iteration can be seen as a simple dynamic programming scheme, whereas policy iteration is a simplex-type algorithm. Moreover, computing an optimal policy can be formulated as a linear optimization problem, as first proposed by d'Epenoux \cite{depenoux1960probleme,depenoux1963probabilistic}, de Ghellinck \cite{deghellinck1960problemes}\ and Manne~\cite{manne1960linear}.  
The \emph{value LP} is given by: 
		\begin{equation}\label{eq:value-LP}
			\begin{aligned}
				\max\; &\sum_{\sigma \in \Sigma}v_\sigma &\\
				\text{subject to }\; & v_\sigma - \gamma \sum_{\tau \in \Sigma} p_a(\tau)v_\tau + s_a = c(a)  &\forall \sigma\in \Sigma, a \in A_\sigma \\
				&s_a \ge 0&\forall a\in A\, .
			\end{aligned}
		\end{equation}
		It is easy to see that this LP is always feasible and bounded.
The dual variables are often called `flux', and the dual of the above is the \emph{min-cost flux LP}:
			\begin{equation}\label{eq:flux-LP}
			\begin{aligned}
				\min\; &\sum_{a\in A}c(a)f_a &\\
				\text{subject to }\; &\sum_{a\in A_\sigma}f_a - \gamma \sum_{\tau \in \Sigma}\sum_{a\in A_\tau}p_a(\sigma)f_a = 1&\forall \sigma \in \Sigma \\
				&f_a \ge 0&\forall a\in A\, .
			\end{aligned}
			\end{equation}
Thus, besides value and policy iteration, one can solve MDPs using general linear programming techniques such as the simplex, interior point, or ellipsoid methods.

The focus of this paper is on strongly polynomial computability of an optimal policy. In such an algorithm, the number of arithmetic operations $(+,-,\times,/)$ and comparisons must be bounded by a polynomial in the number $n=|\Sigma|$ of states and number $m=|A|$ of actions. Moreover, for a rational input the algorithm is required to be in PSPACE: the sizes of numbers during the computations must remain polynomially bounded in the input encoding length.

There is an extensive literature on strongly polynomial MDP algorithms for a fixed discount factor $\gamma<1$; we do not survey the literature on algorithms with improved running times, but only focus on the key conceptual developments. The first such algorithm, due to Ye~\cite{ye2005new}, is a `combinatorial' interior point method with running time dependence $\mathrm{poly}(n,m,\log(1/(1-\gamma)))$. Surprisingly, Ye later showed that simplex with Dantzig's rule and Howard's policy iteration  both run in time 
$\mathrm{poly}(n,m,1/(1-\gamma))$ \cite{Ye::SimplexSPforMDP}; note  the linear dependence on $1/(1-\gamma)$ in these results, in contrast to the logarithmic dependence of the first algorithm. Kitahara and Mizuno~\cite{kitahara2013bound} generalized Ye's simplex result to bound the number of distinct basic feasible solutions of a simplex trajectory as $\mathrm{poly}(n,m,\rho)$, where $\rho$ is an upper bound on the ratio of the largest and smallest nonzero entry over all basic feasible solutions. For the flux LP, this bound is $n/(1-\gamma)$.

There is a long line of research showing exponential and subexponential lower bounds for simplex and policy iteration when the discounts are not fixed. Exponential lower bounds were given for policy iteration  for variable discount and average reward MDPs \cite{melekopoglou1994complexity,fearnley2010exponential}, as well as for discounted MDPs  \cite{hollanders2012complexity}. Similarly there are subexponential lower bounds for randomized pivot rules of the simplex method, again on LPs arising from MDPs~\cite{friedmann2011subexponential}.
The recent work \cite{disser2026lower} presents a general framework for showing lower bounds for any memoryless `ranking-based' pivot rule.

Consider now deterministic MDPs, without any discount bounds. The value LP falls into the special class of monotone two-variable-per-inequality LPs, i.e., LPs where every inequality involves at most two variables, with coefficients of opposite signs, and the objective is to maximize the sum of the variables. Strongly polynomial algorithms are known for such LPs, see \cite{cohen1994improved,hochbaum1994simple}; in fact, such an algorithm can already be obtained using  Megiddo's parametric search technique \cite{megiddo1983towards}. Post and Ye \cite{post2015simplex} showed that simplex with Dantzig's rule is also strongly polynomial in this case. In contrast,  Zhong and Ye very recently showed that Howard's policy iteration is not polynomial for DMDPs \cite{zhong2026policy}. 

\subsection{Straight Line Complexity of Interior Point Methods}
Standard interior point methods (IPMs) are inherently weakly polynomial (i.e., polynomial in the full encoding length of the problem). In a seminal work, Vavasis and Ye \cite{vavasis1996primal} obtained an interior point method with running time polynomial in the number of variables and constraints, as well as the logarithm of  a condition number of the constraint matrix. These running times are strongly polynomial in particular when the entries of the constraint matrix are polynomially bounded rationals, as in 
Tardos's strongly polynomial algorithm for combinatorial LPs \cite{tardos1986strongly}. 
This initiated a line of work that established combinatorial IPMs as perhaps the most powerful and general framework for strongly polynomial linear programming. Ye's aforementioned paper \cite{ye2005new} also falls into this line of work; see also \cite{megiddo1998modified,monteiro2003variant,lan2009polynomial,dadush2024scaling}. 

However, in a surprising negative result, Allamigeon, Benchimol, Gaubert, and Joswig \cite{allamigeon2018log} showed that log-barrier interior point methods \emph{cannot} be strongly polynomial. This unconditional lower bound relies on the concept of \emph{straight line complexity} implicitly introduced in their paper, as explained next. %

We consider primal-dual pairs of linear programs of the standard form for $\mA\in\R^{m\times n}$, $b\in \R^m$, $c\in\R^n$: 
	\begin{equation}\label{eq:LP}\tag{LP}
	\begin{array}{c@{\qquad\qquad}c}
		\min\ c^{\top}x & \max\ b^{\top}y \\[2pt]
		\mathbf{A}x = b,\  x \geq \0_n\, , & \mathbf{A}^{\top} y + s = c,\ s \geq \0_n\, . 
	\end{array}
	\end{equation}
	We let $\cP\coloneqq\{x\in\R^n\,:\, \mA x=b\, ,\, x\ge \0_n\}$ and $\cD\coloneqq\{s\in\R^n\,:\, \exists y\in \R^m\,:\, \mA^\top y+s=c\, ,\, s\ge \0_n\}$ denote the primal and dual feasible regions, and $\cPp\coloneqq \cP\cap\Rpp^n$ and $\cDp\coloneqq \cD\cap\Rpp^n$ the sets of strictly feasible solutions.

	If $\cPp\neq\emptyset$ and $\cDp\neq\emptyset$, then  for each $\mu>0$ there exists a unique pair of primal and dual solutions $(x\cp(\mu),y\cp(\mu),s\cp(\mu))$ with $x\cp_i(\mu)s\cp_i(\mu)=\mu$ for all $i\in [n]$. The set of these solutions forms a smooth algebraic curve called the \emph{central path} that converges to an optimal solution $(x^\star,y^\star,s^\star)$ as $\mu\to 0$. Path following interior point methods produce a sequence of iterates `near' the central path. The choice of the particular neighborhood depends on the method; the weakest assumption is being in the \emph{wide neighborhood} 
\[
\Nw(\theta)\coloneqq \left\{(x,s)\in \cPp\times \cDp\,:\, x_is_i\ge (1-\theta)\cdot \frac{1}{n}x^\top s\quad\forall i\in[n]\right\}\, ,
\]
where $\theta\in [0,1)$. 

The \emph{max central path} is a combinatorial counterpart of the central path \cite{allamigeon2025interior}. Assume $\cPp,\cDp\neq\emptyset$, and let 
 $v^{\star}$ denote the optimum value of the primal and dual LPs. We define the functions $x_i^\mf,s_i^\mf\,:\, \Rp\to \Rp\cup\{\infty\}$ for each $i\in[n]$ such that $x_i^\mf(\alpha)$ and $s_i^\mf(\alpha)$ are the optimal values of the following LPs:\footnote{We will have $\cPp,\cDp\neq\emptyset$ throughout, in which case the max central path curves are finite valued.}
	\[
	\begin{array}{c@{\qquad\qquad}c}
		\max\ x_i & \max\ s_i \\[2pt]
		\mathbf{A}x = b,\ x \geq \mathbf{0}_n & \mathbf{A}^{\top} y + s = c,\ s \geq \mathbf{0}_n \\[2pt]
		c^\top x \leq v^{\star} + \alpha\, , & b^\top y \geq v^{\star} - \alpha\, .
	\end{array}
	\]
These are piecewise linear nondecreasing concave functions, with breakpoints corresponding to primal and dual basic solutions, respectively. The connection to the central path is revealed by the next lemma:
\begin{lemma}[{\cite[Lemma 1.2 and Theorem 4.2]{allamigeon2025interior}}]\label{lem:SLC-approx} If $\cPp,\cDp\neq\emptyset$, then for every $\mu>0$,
\[
	\mu \le x_i^\mf(\mu)s_i^\mf(\mu)\le 2\mu\, ,\quad\forall i\in[n]\, , \,
\]
and
\[
	\frac{x^\mf(n\mu)}{2n}\le x\cp(\mu)\le x^\mf(n\mu)\, \quad\mbox{and}\quad 	\frac{s^\mf(n\mu)}{2n}\le s\cp(\mu)\le s^\mf(n\mu)\, .
\]
\end{lemma}
We now define the straight line complexity of a function.
\begin{definition} For a function $f\,:\, \Rp\to\Rp$ and $\eta\in [0,1]$, the \emph{straight line complexity of $f$ with respect to $\eta$}, denoted as $\SLC_\eta(f)$, is the minimum number of linear segments of a continuous piecewise linear function $h\,:\, \Rp\to\Rp$ such that $\eta f\le h\le f$.\footnote{\cite{allamigeon2025interior} defines straight line complexity with the condition $(1-\eta) f\le h\le f$; we use the definition as in \cite{dadush2026solving}.}
\end{definition}

The straight line complexities $\SLC_\eta(x_i^\mf)$ and $\SLC_\eta(s_i^\mf)$ give natural lower bounds on the number of iterations of any path following method. The following statement is implicit in \cite{allamigeon2018log}; see also \cite{allamigeon2025interior}.
\begin{proposition}\label{prop:lower-bound} Consider an instance of \eqref{eq:LP} with $\cPp,\cDp\neq\emptyset$, and let $\theta\in (0,1)$. Assume that an algorithm traverses through a sequence of iterates $(x^{(t)},s^{(t)})\in \Nw(\theta)$ for $t\in\{0,1,\ldots,T\}$, such that for each $t\in\{0,1,\ldots,T-1\}$, the line segment between $(x^{(t)},s^{(t)})$ and $(x^{(t+1)},s^{(t+1)})$ also falls in $\Nw(\theta)$. Then, there exist values $0<\alpha_1<\alpha_0$ such that whenever 
$(x^{(0)})^\top s^{(0)}\ge \alpha_0$ and  $(x^{(T)})^\top s^{(T)}\le \alpha_1$, the number of steps is lower bounded as
\[
	T\ge \max_{i\in [n]} \max\left\{\SLC_\eta(x_i^\mf),\SLC_\eta(s_i^\mf)\right\}\, \quad \mbox{for}\quad \eta=\frac{1-\theta}{2n}\, . 
\]
\end{proposition}
\begin{proof}
For any $(x,s)\in  \Nw(\theta)$ with $x^\top s=n\mu$,
$x_i s_i \ge (1-\theta)\mu$ for all $i\in [n]$.
By definition, 
 $x\le x^\mf(n\mu)$ and $s\le s^\mf(n\mu)$. For any $i\in [n]$, we have
 \[
 	x_i s^\mf_i(n\mu) \ge x_i s_i \ge (1-\theta)\mu\ge \frac{1-\theta}{2n}x^\mf_i(n\mu) s^\mf_i(n\mu)\, ,
 \]
 where the third inequality uses \Cref{lem:SLC-approx}. Thus, $ x_i^\mf(n\mu)\ge x_i\ge \frac{1-\theta}{2n}x^\mf_i(n\mu)$, i.e., the trajectory of the algorithm, when projected to $x_i$, gives a straight line approximation of $x^\mf_i$ within a factor $(1-\theta)/(2n)$; the same bound holds for the $s_i$ variables.
\end{proof}

The paper  \cite{allamigeon2018log} exhibited an LP with exponential straight line complexity for a sufficiently large parameter $t$. The LP has $2h$ variables and $3h+1$ inequalities, for a parameter $h\ge 2$. We now analyze a variant of their construction. The following LP can be obtained from the system $\mathbf{LW}_h(t)$ in their paper by scaling the variables as  $\ell_i= t^{-i} x_{2i-1}$ and $r_i= t^{-i} x_{2i}$. It follows easily by \cref{lem::diagonalRescaling}. below that the two systems have the same straight line complexities.
	\begin{equation*}
	\begin{aligned}
		\min\; &\ell_1 &\\
		\text{subject to }\; &\ell_1 \le t&\\
		&r_1 \le 1&\\
		&\ell_{i+1} \le  r_i &\forall i\in [h-1]\\
		&\ell_{i+1} \le  \ell_i&\forall i\in [h-1]\\
		&r_{i+1} \le t^{-\frac{1}{2^i}}(r_i+\ell_i)&\forall i\in [h-1]\\
		&r_h\ge 0, \ell_h\ge 0&
	\end{aligned}
	\tag{P}
	\label{LP::ABGJ}
	\end{equation*}
To obtain the standard form as in the dual of \eqref{eq:LP}, we add slack variables corresponding to the inequalities. The paper showed that the  straight line complexity of the slack corresponding to the inequality $\ell_h\ge 0$ is exponential in $h$. Their analysis used arguments in tropical geometry, by analyzing the tropical linear program arising as the log limit for $t\to\infty$. We give a simpler direct proof, by mapping their argument directly to analyzing straight line complexity. In particular, we show that the max central path curve corresponding to $\ell_h$ gives a multiplicative approximation of the square-root function on the interval $[t^{-1},t]$.
\begin{theorem}
	\label{thm::SLCofABGJ-intro}
	Let $h\ge 2$, $t\ge 2^{2^h}$. Then,
	the straight line complexity of the max central path of the slack of the inequality $\ell_h\ge 0$ in \eqref{LP::ABGJ} with respect to parameter $\eta\in(0,1)$ is at least $2^{h-4}/ (h-\log_2 \eta)$.
\end{theorem}
Subsequently, \cite{allamigeon2022no} showed an even stronger impossibility result: any IPM following a self-concordant barrier function cannot be strongly polynomial. This can be shown using a generalization of \Cref{lem:SLC-approx} to the (primal) central path defined by a self-concordant barrier, and showing that it still multiplicatively approximates $x^\mf$, where the approximation factor depends on the self-concordance parameter, see \cite[Proposition 10.1]{allamigeon2025interior}.

\medskip

These negative results were complemented by the development of IPMs whose running times match the straight line complexity lower bounds up to a strongly polynomial factor; the running time has a $\log(1/\eta)$ dependence on the SLC parameter $\eta$. The first such algorithm was given in \cite{allamigeon2025interior}, followed by a faster trust region variant in \cite{dadush2026trust}. In particular, the number of iterations of these algorithms is strongly polynomial whenever the previous combinatorial IPMs such as \cite{vavasis1996primal,dadush2024scaling} are strongly polynomial, such as when the logarithm of the circuit imbalance measure is polynomially bounded. In the setting where the ratio of the largest and smallest nonzero entries over all basic solutions is bounded as $\rho$, as in \cite{kitahara2013bound}, one gets $\SLC_{\eta}(x_i^\mf)\le 2$ for $\eta=1/\rho$ (see also \mbox{\cite{DKNOV_mincost}}).  In particular, these algorithms are strongly polynomial for discounted MDPs, with running time dependence on $\log(1/(1-\gamma))$. We note that to get a strongly polynomial algorithm, besides the straight line complexity bounds one also needs to address technical issues of initialization and maintaining bounded encoding lengths; the paper \cite{dadush2026solving} developed general techniques for these.

This framework was used to obtain the first strongly polynomial algorithm for LPs with at most two nonzero entries per row or column \cite{dadush2024strongly}, see the full versions in the papers \cite{dadush2026solving,DKNOV_mincost}. This class of problems also contains deterministic MDPs for variable discount factors. Thus, it remained a natural open question whether these IPMs may also be strongly polynomial for general MDPs, that is, whether the dependence of their running time on $\log(1/(1-\gamma))$ can be avoided, even for a single discount factor $\gamma<1$ that is part of the input.

The main result of this paper gives a negative answer to this question. We present an MDP  with  discount factor $\gamma=1-\delta$ for sufficiently small $\delta>0$, where some variable has exponential straight line complexity; the MDP is obtained by a modification of \eqref{LP::ABGJ}. The number of states is $2h+1$, and the value LP is given as follows.
\begin{equation}
	\begin{aligned}
		\max\; &v_\sigma + \sum_{i=1}^{h} (v_i^\ell + v_i^r) &\\
		\text{subject to }\; &v_\sigma \le (1-\delta)v^\ell_h&\\
		&v^\ell_1 \le 1 + (1-\delta)v_\sigma&\\
		&v^\ell_1 \le 0&\\
		&v^r_1\le t^{-1} + (1-\delta)v_\sigma&\\
		&v^\ell_{i+1}\le t^{-1}v^\ell_i + (1-\delta-t^{-1})v_\sigma& \forall i\in [h-1]\\
		&v^\ell_{i+1}\le t^{-1}v^r_i + (1-\delta-t^{-1})v_\sigma&\forall i\in [h-1]\\
		&v^r_{i+1}\le t^{-1-2^{-i}}(v^\ell_i+v^r_i) + (1-\delta-2t^{-1-2^{-i}})v_\sigma&\forall i\in [h-1]
	\end{aligned}
	\tag{Q}
	\label{LP::MDP}
\end{equation}
All coefficients of the variables on the right-hand sides are nonnegative, and in every row they sum to exactly $1-\delta$, except in the constraint $v_1^\ell\le 0$. However, this constraint $v^\ell_1\le 0$ is equivalent to $v^\ell_1\le(1-\delta)v^\ell_1$, i.e., it belongs to a zero-cost loop at $\ell_1$. Hence,  \eqref{LP::MDP} is of the form  \eqref{eq:value-LP}; in particular, it is feasible and bounded.

\begin{theorem}\label{thm:main}
	Let $h\ge 2$, $t\ge 2^{2^h}$ and $\delta\in (0,t^{-h-3}]$. Then,
the straight line complexity of the max central path of the slack variable of $v_\sigma \le (1-\delta)v^\ell_h$ in \eqref{LP::MDP} with respect to parameter $\eta\in(0,1)$ is at least $2^{h-4}/ (h + \log_2(2h+1)-\log_2 \eta)$.
\end{theorem}
The theorem covers the value LP \eqref{eq:value-LP}. This implies that the straight line complexity  for the flux LP \eqref{eq:flux-LP} is also exponential, because $\SLC_{\eta/4}(x^\mf_i)\le 2\SLC_{\eta/4}(s^\mf_i)$ for all $i\in[n]$ according to \cite[Lemma 4.5]{allamigeon2025interior}.

\section{Preliminaries}
	We start by summarizing some useful  properties of the straight line complexity.
	Firstly, it is immediate that the straight line complexity of the max central path is invariant under positive diagonal rescalings of the LP variables, see e.g., {\cite[Lemma 2.9]{dadush2026solving}}.

\begin{lemma}
	\label{lem::diagonalRescaling}
	Let $(\mA,b,c)$ be an instance of \eqref{eq:LP}, $\mD\in \mathbb{R}^{n\times n}$ a positive diagonal matrix, and $(\mA\mD,b,\mD c)$ a second instance of \eqref{eq:LP}. Let $(x_i^\mf, s_i^\mf)$ and $(\overline x_i^\mf, \overline s_i^\mf)$ be their respective max central paths. Then 
	$\SLC_\eta(x_i^\mf) = \SLC_\eta(\overline x_i^\mf)$ and $\SLC_\eta(s_i^\mf) = \SLC_\eta(\overline s_i^\mf)$ for all $i\in [n]$ and $\eta \in [0,1]$.
\end{lemma}

Secondly, the straight line complexity of arbitrary monotone increasing concave functions is approximately preserved under rescaling their argument. %

\begin{lemma}%
\label{lem::SLCargumentScaling}
	Let $f,g : {\mathbb{R}_{\ge 0}} \to \mathbb{R}_{\ge 0}$ be two  concave functions and $\kappa \in (0,1)$ such that $f(\kappa\cdot\alpha)\le g(\alpha)\le f(\alpha)$ for all $\alpha\ge 0$. For any $\eta\in (0,1)$, the straight line complexity of $g$ with respect to $\eta$ is at least the straight line complexity of $f$ with respect to $\kappa \cdot \eta$.
\end{lemma}
\begin{proof}
	Let $\mathfrak{g}$ be any piecewise linear function with $\eta g \le \mathfrak{g} \le g$. We have that $\mathfrak{g} \le g \le f$, as well as 
	\[
	\eta \kappa f(\alpha ) \le \eta \kappa g(\alpha / \kappa ) \le \eta g(\alpha) \le \mathfrak{g}(\alpha)\, ,
	\]
	where the second inequality follows by concavity.
	Hence $\mathfrak{g}$ is a straight line approximation of $f$ with parameter $\kappa \eta$.
\end{proof}

Finally, we recall a standard result about the value LPs of MDPs:

\begin{lemma}[\cite{CottleVeinott1972PolyhedralSets}]\label{lem::MDPproperties}
	Let $v$, $w$ be feasible solutions of the value LP \eqref{eq:value-LP} of an MDP. Then $\max(v,w)$ is also a feasible solution, where the maximum is taken entry-wise. Further, for any $\lambda > 0$ we have that $v-\lambda\1_n$ is a feasible solution, since $\sum_{\tau\in\Sigma}\tv_a(\tau)\le 1$ for every action $a$.
\end{lemma}

	\section{A simple exponential straight line complexity bound}
	\label{sec::AnalysisABGJ}
We present a new proof of \Cref{thm::SLCofABGJ-intro}, showing that 
for sufficiently large $t$, the straight line complexity of the variable $\ell_h$ in the LP \eqref{LP::ABGJ}  is exponential in $h$.
The corresponding max central path curve is defined by the following LP for $\alpha\le t$; we use the simpler notation $\Ppath(\alpha)$:
	\begin{align*}
	\Ppath(\alpha) &\coloneqq \max\; \ell_h &\\
	\text{subject to }\; \ell_1 &\le \alpha&\\
	r_1 &\le 1&\\
	\ell_{i+1} &\le  r_i &\forall i\in [h-1]\\
	\ell_{i+1} &\le  \ell_i&\forall i\in [h-1]\\
	r_{i+1} &\le t^{-\frac{1}{2^i}}(r_i+\ell_i)&\forall i\in [h-1]\\
	r_h&\ge 0, \ell_h\ge 0\, .&
\end{align*}
The interesting value range will be $\alpha \in [t^{-1},t]$. %
We start by observing that, apart from the nonnegativity constraints, every constraint bounds a variable from above by a nondecreasing function of lower-indexed variables. Hence, making the smallest upper bound tight for each variable in turn yields a componentwise largest solution, which is nonnegative, i.e., we may simplify to
\begin{align*}
	\Ppath(\alpha) &=\; \ell_h &\\
	\text{subject to }\; \ell_1 &= \alpha&\\
	r_1 &= 1&\\
	\ell_{i+1} &=  \min\{r_i,\ell_i\} &\forall i\in [h-1]\\
	r_{i+1} &= t^{-\frac{1}{2^i}}(r_i+\ell_i)&\forall i\in[h-1]
\end{align*}
Next, we estimate $r_i+\ell_i$ as $\max\{r_i,\ell_i\}$, giving%
\begin{align*}
	\tilde \Ppath(\alpha) &\coloneqq\; \tilde \ell_h &\\
	\text{subject to }\; \tilde \ell_1 &= \alpha&\\
	\tilde r_1 &= 1&\\
	\tilde \ell_{i+1} &=  \min\{\tilde r_i,\tilde\ell_i\} &\forall i\in [h-1]\\
	\tilde r_{i+1} &= t^{-\frac{1}{2^i}}\max\{\tilde\ell_i,\tilde r_i\}&\forall i\in [h-1]
\end{align*}

\begin{lemma}
	\label{lem::approximationLoss}
	$\frac{1}{2^{h-1}}\Ppath(\alpha) \le \tilde \Ppath(\alpha) \le \Ppath(\alpha)$.
\end{lemma}
\begin{proof}
	Fix some $\alpha$, and let $\ell,r$ and $\tilde \ell, \tilde r$ be the solutions giving $\Ppath(\alpha)$ and $\tilde \Ppath(\alpha)$ respectively.
	We show by induction on $i$ that $2^{1-i}\ell_i\le\tilde \ell_{i} \le \ell_i$ and $2^{1-i}r_i\le\tilde r_{i} \le r_i$. These clearly hold at $i=1$, and the induction step follows by noting that  $\frac{a+b}{2}\le\max\{a,b\}\le a+b$ for $a,b\ge 0$.
\end{proof}

We next show that this system of equations computes a good approximation of $\sqrt{\alpha/t}$. Let $\operatorname{dist}(a,S)$ denote the distance of $a\in\R$ from the set $S\subseteq\R$.
\begin{lemma}
	\label{lem::squareRootLattice}
	Fix some $\alpha \in [t^{-1},t]$ and write $\alpha = t^z$. For $\tilde{\ell},\tilde{r}$ realizing $\tilde{\Ppath}(\alpha)$ we have   $\tilde \ell_i = \sqrt{\alpha/t}\cdot t^{\delta_i / 2}$ and $\tilde r_i = \sqrt{\alpha/t}\cdot t^{2^{1-i}-\delta_i/2}$ for all  $i\in [h]$, where $\delta_i \coloneqq \operatorname{dist}(z+1, 2^{3-i}\mathbb{Z})$.
\end{lemma}
\begin{proof}
Let us 
 write $\tilde\ell_i = t^{a_i}$, $\tilde r_i = t^{b_i}$, and track the sums and differences $q_i = a_i + b_i$ and $d_i = a_i - b_i$.
 We can observe that
 \[
 q_i = z - \sum_{j=1}^{i-1}2^{-j} = z-1 + 2^{1-i}%
 \quad\forall i\in [2,h]\,.\]
  Substituting $a_i = \frac{1}{2}(q_i + d_i)$ and $b_i = \frac{1}{2}(q_i - d_i)$, and noting that $\sqrt{\alpha/t}=t^{(z-1)/2}$, both claims are equivalent to 
	\begin{equation}\label{eq:d-i-form}
		d_i = \delta_i - 2^{1-i}\, .
	\end{equation}
	We show this by induction.
	For $i = 1$ we have $d_1 = z$, and $\delta_1 = \operatorname{dist}(z+1, 4\mathbb{Z}) = z+1$ since $z + 1 \in [0,2]$, so $d_1 = \delta_1 - 1$.

	For the induction step, let $\kappa\coloneqq 2^{3-i}$, so that $\delta_i = \operatorname{dist}(z+1, \kappa\mathbb{Z}) \in [0, \kappa/2]$. Since $\frac{\kappa}{2}\mathbb{Z} = \kappa\mathbb{Z} \cup (\kappa\mathbb{Z} + \frac{\kappa}{2})$, and the distance from $z+1$ to $\kappa\mathbb{Z} + \frac{\kappa}{2}$ is $\frac{\kappa}{2} - \delta_i$, we get
	\[
		\delta_{i+1} = \min\left\{\delta_i, \tfrac{\kappa}{2} - \delta_i\right\} = \tfrac{\kappa}{4} - \left|\delta_i - \tfrac{\kappa}{4}\right| = 2^{1-i} - \left|\delta_i - 2^{1-i}\right|.
	\]
	Further, from the definition  $d_{i+1}=a_{i+1}-b_{i+1}$ it is easy to show that
	\[
	d_{i+1} = 2^{-i} - |d_{i}|\, . \]
	Using the induction hypothesis,
	\[
		d_{i+1} = 2^{-i} - |d_i| = 2^{-i} - \left|\delta_i - 2^{1-i}\right| = \delta_{i+1} - 2^{1-(i+1)}\, .
	\]
	This completes the proof of \eqref{eq:d-i-form}, and hence the claimed formulas follow.
\end{proof}

\begin{corollary}
	\label{Cor::SqrtOnGrid}
	Let $\alpha = t^z \in [t^{-1}, t]$ with $z+1 \in 	2^{3-h}\mathbb{Z}$.
	Then, $\tilde \Ppath(\alpha)= \sqrt{\frac\alpha t}$ holds.
\end{corollary}

\subsection{Bounding the Straight Line Complexity}

We now turn to estimating the SLC of $\tilde \Ppath$. To be able to apply this proof later, we estimate the SLC of slightly perturbed versions of $\tilde \Ppath$.
\begin{lemma}
	\label{lem::SLCofApproximateABGJ}
Let $t\ge 2^{2^h}$ and let $\varepsilon\, :\, [t^{-1}, t] \to \Rp$ be a function with $\varepsilon(\alpha) \le t^{-2}$ for all $\alpha$.
 Let $\mathfrak{\Ppath}\,\colon[t^{-1},t]\to\R$ be a piecewise linear function and $\lambda \in \mathbb{R}_{\ge 2}$ such that $2^{-\lambda} \cdot (\tilde \Ppath + \varepsilon) \le \mathfrak{\Ppath} \le \tilde \Ppath + \varepsilon$. 
	 Then, $\mathfrak{\Ppath}$ has at least $2^{h-4}/ \lambda $ linear segments. 
\end{lemma}

\begin{proof}
	We first assume that $\lambda=2^{j}$ for $j\le h-3$ and $j \ge 2$.
	The proof follows from evaluating $\tilde{\Ppath}$ at points $\alpha = t^z$, where $z = 2^{3-h}k$ with $k \in \{0, -\lambda/2, -\lambda, -3\lambda/2, \dots, -2^{h-3}\}$; note that $\lambda/2$ is an integer. By \Cref{Cor::SqrtOnGrid}, $\tilde \Ppath(\alpha) = \sqrt{\alpha / t}$. For convenience we will write $\rho=t^{-\lambda 2^{3-h}}$.
	
	Now suppose that $\mathfrak{\Ppath}$ is linear on the interval $I \coloneqq [\rho^{i+1},\rho^{i}]$ for some integer $0\le i<2^{h-3}/\lambda$.
	In particular, we can obtain $\mathfrak{\Ppath}\big(\rho^{i+1/2}\big)$ by linear interpolation as

\begin{align*}
	\mathfrak{\Ppath}\big(\rho^{i+1/2}\big) &= \mathfrak{\Ppath}\big(\rho^{i+1}\big) + \frac{\rho^{i+1/2} - \rho^{i+1}} { \rho^{i} - \rho^{i+1}} \big(\mathfrak{\Ppath}\big(\rho^{i}\big)- \mathfrak{\Ppath}\big(\rho^{i+1}\big)\big)\\
	&= \frac{1}{1+\rho^{1/2}}\mathfrak{\Ppath} (\rho^{i+1}) + \frac{\rho^{1/2}}{1+\rho^{1/2}} \mathfrak{\Ppath} (\rho^{i}) 
\end{align*}
	We can bound 
\begin{align*}
	\mathfrak{\Ppath}\big(\rho^{i+1/2}\big)
	&= \frac{1}{1+\rho^{1/2}}\mathfrak{\Ppath} (\rho^{i+1}) + \frac{\rho^{1/2}}{1+\rho^{1/2}} \mathfrak{\Ppath} (\rho^{i}) \\
	&\le \frac{1}{1+\rho^{1/2}}\tilde{\Ppath} (\rho^{i+1}) + \frac{\rho^{1/2}}{1+\rho^{1/2}} \tilde{\Ppath} (\rho^{i}) + t^{-2}\\
	&= \frac{1}{\sqrt t}  \left( \frac{1}{1+\rho^{1/2}}\rho^{\frac{i+1}{2}} + \frac{\rho^{1/2}}{1+\rho^{1/2}}\rho^{\frac{i}{2}} \right)  +t^{-2}\\
	&= \frac{2}{1+\rho^{1/2}}\frac{1}{\sqrt t}  \rho^{\frac{i+1}{2}}   +t^{-2}\\
	&= \frac{2}{1+\rho^{1/2}}\rho^{1/4} \tilde{s}\big(\rho^{i+1/2}\big)   +t^{-2}\\
	&< 2\rho^{1/4} \tilde{s}\big(\rho^{i+1/2}\big)   +t^{-2}
\end{align*}

Now notice that $\tilde{\Ppath}(\alpha)\ge\sqrt{\alpha/t}\ge t^{-1}$ for all $\alpha\in[t^{-1},t]$ by \cref{lem::squareRootLattice}, so we get 
\begin{align*}
\mathfrak{\Ppath}\big(\rho^{i+1/2}\big) &< \big(2\rho^{1/4} + t^{-1}\big) \tilde{s}\big(\rho^{i+1/2}\big) \\
&= (2t^{-\lambda 2^{1-h}} +t^{-1} )\tilde{\Ppath}\big(\rho^{i+1/2}\big)\\
&\le (2\cdot2^{-2^h2^j2^{1-h}} + 2^{-2^h}) \tilde \Ppath \big(\rho^{i+1/2}\big) \\
&\le (2\cdot 2^{-2\lambda} + 2^{-8\lambda})\tilde\Ppath \big(\rho^{i+1/2}\big) \le 2^{-\lambda}\tilde\Ppath \big(\rho^{i+1/2}\big). 
\end{align*}

Thus, $\mathfrak{\Ppath}$ cannot approximate $\tilde \Ppath$ at $\alpha = \rho^{i+1/2}$, unless it contains a breakpoint in the interval $I$. There are $2^{h-3}/\lambda$ such intervals, each containing at least one breakpoint in its interior; hence $\mathfrak{\Ppath}$ has more than $2^{h-3}/\lambda$ linear segments.
To extend this to all $\lambda$, observe that we can apply the proof to $\lambda' = \min_i\{ 2^i \mid 2^i> \lambda \}$, observing that $\lambda' \le 2\lambda$. If $\lambda'>2^{h-3}$, then $\lambda\ge 2^{h-3}$ and the claimed bound $2^{h-4}/\lambda\le 1/2$ holds trivially.
\end{proof}

\begin{corollary}
	\label{cor::SLCofABGJ}
	Let $t\ge 2^{2^h}$ and
	let $\varepsilon : [t^{-1}, t] \to \mathbb{R}_{\ge 0}$ be a function with $\varepsilon(\alpha) \le t^{-2}$ for all $\alpha$.
	Let $\mathfrak{\Ppath}\,\colon[t^{-1},t]\to\R$ be a piecewise linear function and $\lambda>0$ such that
	$2^{-\lambda} \cdot (\Ppath + \varepsilon) \le \mathfrak{\Ppath} \le \Ppath + \varepsilon$.
	Then $\mathfrak{\Ppath}$ has at least $2^{h-4}/ (h+\lambda)$ linear segments.
\end{corollary}
\begin{proof}
	By \cref{lem::approximationLoss}, we have in particular $2^{-h}\Ppath \le \tilde \Ppath \le \Ppath$.
	Set $\varepsilon' \coloneqq 2^{-h}\varepsilon$, so that $0 \le \varepsilon' \le \varepsilon \le t^{-2}$. Then
	\[
		2^{-h}\mathfrak{\Ppath} \le 2^{-h}\Ppath + 2^{-h}\varepsilon \le \tilde \Ppath + \varepsilon',
	\]
	and
	\[
		2^{-h}\mathfrak{\Ppath} \ge 2^{-\lambda-h}(\Ppath + \varepsilon) \ge 2^{-(\lambda+h)}(\tilde \Ppath + \varepsilon').
	\]
	Applying \cref{lem::SLCofApproximateABGJ} with $\lambda + h$ and $\varepsilon'$ shows that $2^{-h}\mathfrak{\Ppath}$ has at least $2^{h-4}/(\lambda+h)$ linear segments.
	Since $\mathfrak{\Ppath}$ and $2^{-h}\mathfrak{\Ppath}$ have the same number of segments, the same bound holds for $\mathfrak{\Ppath}$.
\end{proof}

\cref{thm::SLCofABGJ-intro} follows directly by observing that $\Ppath$ is the coordinate associated to the slack of $\ell_h \ge 0$ of the max central path of \labelcref{LP::ABGJ}, using   $\lambda = -\log_2(\eta)$ and $\varepsilon\equiv 0$.

\section{An MDP with exponential straight line complexity}

We will describe an MDP whose value LP is (almost) \labelcref{LP::ABGJ}. We start by noting that \labelcref{LP::ABGJ} already is close to an MDP, in that every row of the constraint system has a single positive entry $1$, and other entries that sum up to at least $-1$ (using $t\ge 2^{2^h}$). 
The differences consist of the non-negativity constraints at $r_h$ and $\ell_h$, and the objective function is minimized rather than maximized. The non-negativity can be handled relatively easily. However, the minimization corresponds to an MDP with one unit of \emph{demand} at $\ell_1$, and unlimited supply at $r_h$ and $\ell_h$. We now show how to obtain the MDP value LP \eqref{LP::MDP} to fix this.

Intuitively, we can exchange the one unit of demand at $\ell_1$ for one unit of supply at a new state $\sigma$ by making sure that flux only terminates at $\sigma$ or at $\ell_1$. Thus, all flux must ultimately reach $\ell_1$, satisfying its demand. All flux that would ordinarily have terminated in \labelcref{LP::ABGJ} gets returned to $\sigma$, from where we can send it to $\ell_h$, thus simulating the arbitrary supply. To realize a uniform discount, a constant fraction $\delta$ is lost in each step. However, choosing $\delta>0$ small enough this loss turns out to be negligible. We now restate the system \eqref{LP::MDP} for convenience; we choose  $\delta\in (0,t^{-h-3}]$.
\begin{equation}
	\begin{aligned}
		\max\; &v_\sigma + \sum_{i=1}^{h} (v_i^\ell + v_i^r) &\\
		\text{subject to }\; &v_\sigma \le (1-\delta)v^\ell_h&\\
		&v^\ell_1 \le 1 + (1-\delta)v_\sigma&\\
		&v^\ell_1 \le 0&\\
		&v^r_1\le t^{-1} + (1-\delta)v_\sigma&\\
		&v^\ell_{i+1}\le t^{-1}v^\ell_i + (1-\delta-t^{-1})v_\sigma& \forall i\in [h-1]\\
		&v^\ell_{i+1}\le t^{-1}v^r_i + (1-\delta-t^{-1})v_\sigma&\forall i\in [h-1]\\
		&v^r_{i+1}\le t^{-1-2^{-i}}(v^\ell_i+v^r_i) + (1-\delta-2t^{-1-2^{-i}})v_\sigma&\forall i\in [h-1]
	\end{aligned}
	\tag{Q}
	\label{LP::MDP-2}
\end{equation}

We first modify the MDP to maximize only  $v_\sigma$:

\begin{equation}
	\begin{aligned}
		\max\; &v_\sigma &\\
		\text{subject to }\; &v_\sigma \le (1-\delta)v^\ell_h&\\
		&v^\ell_1 \le 1 + (1-\delta)v_\sigma&\\
		&v^\ell_1 \le 0&\\
		&v^r_1\le t^{-1} + (1-\delta)v_\sigma&\\
		&v^\ell_{i+1}\le t^{-1}v^\ell_i + (1-\delta-t^{-1})v_\sigma& \forall i\in [h-1]\\
		&v^\ell_{i+1}\le t^{-1}v^r_i + (1-\delta-t^{-1})v_\sigma&\forall i\in [h-1]\\
		&v^r_{i+1}\le t^{-1-2^{-i}}(v^\ell_i+v^r_i) + (1-\delta-2t^{-1-2^{-i}})v_\sigma&\forall i\in [h-1]
	\end{aligned}
	\tag{Q$'$}
	\label{LP::MDP-SingleSupply}
\end{equation}

To start, we observe that this modification does not increase the straight line complexity by too much. We note that this lemma is not particular for our example, but holds for the straight line complexities between the value LP of and MDP and the LP where only one of the values is maximized in the objective.

\begin{lemma}\label{lem::initial supplies}
We write $\phi(\alpha)$ and $\phi'(\alpha)$ for the max central paths of the slack variable of 
	\[
		v_\sigma \le (1-\delta)v^\ell_h
	\]
	
	for \labelcref{LP::MDP-2} and \labelcref{LP::MDP-SingleSupply} respectively. We have
	\[
	\phi'(\alpha/(2h+1)) \le \phi(\alpha) \le \phi'(\alpha).
	\]
\end{lemma}
\begin{proof}
	Let $v^\star\in\R^{2h+1}$ be the optimum valuation of \labelcref{LP::MDP-2}, i.e., the entry-wise maximum over all feasible valuations. This global maximum exists, as \labelcref{LP::MDP-2} is feasible and bounded, and all variables are bounded from above by some function of $v_\sigma$. 
		Suppose $\phi(\alpha)$ is attained by a valuation $v\in\R^{2h+1}$. We have that $(v^\star_\sigma - v_\sigma) \le \1_{2h+1}^\top(v^\star-v) \mathrel{\le} \alpha$. Thus, $v$ is a feasible realization of $\phi'(\alpha)$, and hence 
	\[
	\phi(\alpha) \le \phi'(\alpha).
	\]
	To see the other inequality, let $v'$ be a valuation attaining $\phi'(\alpha/(2h+1))$. Define $v\coloneqq\max\left\{v', v^\star-\frac{\alpha}{2h+1}\1_{2h+1}\right\}$, where the maximum is taken entry-wise. 
	Observe that $v$ is a feasible solution of \labelcref{LP::MDP-2} by \cref{lem::MDPproperties}. 
	
	From construction we get that $v_\sigma = v_\sigma'$, as well as $v \ge v'$ entry-wise. In particular this implies that the slack at the considered inequality is at least as large for $v$ as it is for $v'$. We obtain
	\[
	\1_{2h+1}^\top(v^\star - v) \le \1_{2h+1}^\top \left( \frac{\alpha}{2h+1}\1_{2h+1}\right)=\alpha,
	\]
	and thus have that $v$ is a feasible realization for $\phi(\alpha)$, i.e., $\phi(\alpha) \ge \phi'(\alpha / (2h+1))$.
\end{proof}
Applying \cref{lem::SLCargumentScaling} we can see that the straight line complexity of \labelcref{LP::MDP-2} with respect to $\eta$ is at least that of \labelcref{LP::MDP-SingleSupply} with respect to $\frac{\eta}{2h+1}$. 
We continue analyzing \labelcref{LP::MDP-SingleSupply}.

First, apply the following transformation to any solution $v\in \mathbb{R}^{2h+1}$ of \labelcref{LP::MDP-SingleSupply}:

\[
	\Psi: v \mapsto (x,\xi), \text{ s.t. } \xi = -v_\sigma,\; x^r_i = t^{i}(v^r_i - v_\sigma),\; x^\ell_i=t^{i}(v^\ell_i - v_\sigma)
\]

Note that $\Psi$ is bijective, and the feasible solutions of \labelcref{LP::MDP-SingleSupply} are transformed into the feasible solutions for the following LP:
\begin{equation}
	\begin{aligned}
		\min\; &\xi &\\
		\text{subject to }\; &x^\ell_1 \le t{}+\delta t\,\xi&\\
		 &x^r_1 \le 1{}+\delta t\,\xi&\\
		 &x^\ell_{i+1} \le  x^r_i{}+\delta t^{i+1}\xi &\forall i\in [h-1]\\
		&x^\ell_{i+1} \le  x^\ell_i{}+\delta t^{i+1}\xi &\forall i\in [h-1]\\
		&x^r_{i+1} \le t^{-2^{-i}} (x^\ell_i+x^r_i){}+\delta t^{i+1}\xi &\forall i\in [h-1]\\
		&x^\ell_1 \le t\xi&\\
		&x^\ell_h \ge -\frac{\delta t^{h}}{1-\delta}\xi &
	\end{aligned}
	\tag{Q$''$}
	\label{LP::MDPTransformed}
\end{equation}

\begin{observation}
	Any feasible solution $(x,\xi)$ to \labelcref{LP::MDPTransformed} has $\xi \ge 0$. 
\end{observation}
\begin{proof}
	Suppose we have a solution $(x,\xi)$ where $\xi <0$. We see that 
	\[x^\ell_h \le x^\ell_{h-1}\le \dots \le x^\ell_1 \le t\xi\le 0\, ,\]
	using that the terms $\delta t^{i+1}\xi$ are negative.
	However, we also have $x^\ell_h \ge -\frac{\delta t^{h}}{1-\delta}\xi > 0$, a contradiction.
\end{proof}

Since $0$ is feasible for \labelcref{LP::MDPTransformed}, the optimum is attained with $\xi = 0$. We can further see that the transformation does not affect the straight line complexity.
\begin{lemma}
	\label{lem::SLCinvariantUnderScalingAffineShift}
	Let $s$ be the slack of the constraint $v_\sigma \le (1-\delta)v^\ell_h$ of \labelcref{LP::MDP-SingleSupply}, and $s'$ the slack of the final constraint $x^\ell_h \ge -\frac{\delta t^{h}}{1-\delta}\xi$ of \labelcref{LP::MDPTransformed}. Then $s'^{\mf}(\alpha) = \frac{t^h}{1-\delta}\, s^{\mf}(\alpha)$ for all $\alpha \ge 0$. In particular, the straight line complexities of \labelcref{LP::MDP-SingleSupply} and \labelcref{LP::MDPTransformed} with respect to these slacks are identical.
\end{lemma}

\begin{proof}
	 $s$ is the slack variable given by
	\[
		v_\sigma + s = (1-\delta)v^\ell_h,
	\]
	and $s'$ by
	\[
		x^\ell_h - s' = -\frac{\delta t^{h}}{1-\delta}\,\xi.
	\]

	We have $(x,\xi) = \Psi(v)$. Substituting $x^\ell_h = t^h(v^\ell_h - v_\sigma)$ and $\xi = -v_\sigma$ gives
	\[
		s' = x^\ell_h + \frac{\delta t^{h}}{1-\delta}\,\xi
		= t^h v^\ell_h - t^h\left(1 + \frac{\delta}{1-\delta}\right) v_\sigma
		= \frac{t^h}{1-\delta}\big((1-\delta)v^\ell_h - v_\sigma\big)
		= \frac{t^h}{1-\delta}\, s.
	\]
	Note that $\frac{t^h}{1-\delta} > 0$, as $0 < \delta < 1$.
	
	We can further observe that $\Psi$ only changes the sign of the objective value, where the optimum is attained at $0$. 
	Hence the optimality gap is preserved under $\Psi$, and we get
	
	\[s'^{\mf}(\alpha) = \frac{t^h}{1-\delta}\, s^{\mf}(\alpha).\]
	
	Since $s'^{\mf}$ and $s^{\mf}$ are identical up to rescaling by a positive constant, they have the same straight line complexity.
	
\end{proof}

Thus we can bound the straight line complexity of \labelcref{LP::MDP-SingleSupply} by bounding the straight line complexity of \labelcref{LP::MDPTransformed}, which we do via the following expression:

\begin{equation}
	\begin{aligned}
		q(\alpha) \coloneqq \max\; &x^\ell_h &\\
		\text{subject to }\; &x^\ell_1 \le t{}+\delta t\,\alpha&\\
		&x^r_1 \le 1{}+\delta t\,\alpha&\\
		 &x^\ell_{i+1} \le  x^r_i{}+\delta t^{i+1}\alpha &\forall i\in [h-1]\\
&x^\ell_{i+1} \le  x^\ell_i{}+\delta t^{i+1}\alpha &\forall i\in [h-1]\\
&x^r_{i+1} \le t^{-2^{-i}} (x^\ell_i+x^r_i){}+\delta t^{i+1}\alpha &\forall i\in [h-1]\\
		&x^\ell_1 \le t\alpha&\\
		&x^\ell_h \ge0 &\\
		&x^r_h \ge0 &
	\end{aligned}
	\tag{Q$'''$}
	\label{LP::StraightLineMDPTransformed}
\end{equation}

Notice that we have replaced the final constraint by $x^\ell_h \ge 0$, restricting the solution set. However, this does not affect the maximum, as $\xi \ge 0$. 
We also add in the constraint $x^r_h \ge 0$, again not changing the maximum, since this inequality holds for the componentwise largest solution.

Note that $q$ does not properly control the straight line complexity of the max central path of \labelcref{LP::MDPTransformed}, since that lives on the slack variables of the LP. That is, the max central path of the slack variable associated to $x^\ell_h \ge -\frac{\delta t^{h}}{1-\delta}\xi $ is $q(\alpha) +  \frac{\delta t^{h}}{1-\delta} \cdot \alpha$. Indeed, this max central path is the maximum of $x^\ell_h+\frac{\delta t^{h}}{1-\delta}\xi$ over the feasible solutions of \labelcref{LP::MDPTransformed} with $\xi\le\alpha$. Increasing $\xi$ relaxes every constraint that contains $\xi$ and increases the objective, so $\xi=\alpha$ at the optimum, and the maximum of $x^\ell_h$ is then $q(\alpha)$.

The function $q$ is close to a rescaling of $\Ppath$:

\begin{lemma}\label{lem::qVersusS}
	For all $\alpha\in[0,1]$, we have $\Ppath(t\alpha)\le q(\alpha)\le \Ppath(t\alpha)+2\delta t^h\alpha$.
\end{lemma}
\begin{proof}
	As in the analysis of $\Ppath$ in \cref{sec::AnalysisABGJ}, every constraint of \labelcref{LP::StraightLineMDPTransformed} other than the nonnegativity constraints bounds a variable from above by a nondecreasing function of lower-indexed variables, so $q(\alpha)=x^\ell_h$ for the componentwise largest solution $x$. Since $\alpha\le 1$, it is given by $x^\ell_1=\min\{t+\delta t\alpha,\, t\alpha\}=t\alpha$, $x^r_1=1+\delta t\alpha$, and
	\[
	x^\ell_{i+1}=\min\{x^r_i,x^\ell_i\}+\delta t^{i+1}\alpha\, ,\qquad x^r_{i+1}=t^{-2^{-i}}(x^\ell_i+x^r_i)+\delta t^{i+1}\alpha\qquad\forall i\in[h-1]\, .
	\]
	Let $\ell,r$ be the solution giving $\Ppath(t\alpha)$, i.e., $\ell_1=t\alpha$, $r_1=1$, $\ell_{i+1}=\min\{r_i,\ell_i\}$ and $r_{i+1}=t^{-2^{-i}}(r_i+\ell_i)$, and let $D_i\coloneqq\delta(t+t^2+\dots+t^i)$. We show by induction on $i$ that
	\[
	\ell_i\le x^\ell_i\le \ell_i+D_i\alpha\quad\text{and}\quad r_i\le x^r_i\le r_i+D_i\alpha\, .
	\]
	This holds for $i=1$. In the induction step the lower bounds are immediate, and
	\begin{align*}
		x^\ell_{i+1}&\le \min\{r_i,\ell_i\}+D_i\alpha+\delta t^{i+1}\alpha=\ell_{i+1}+D_{i+1}\alpha\, ,\\
		x^r_{i+1}&\le t^{-2^{-i}}(\ell_i+r_i)+2t^{-2^{-i}}D_i\alpha+\delta t^{i+1}\alpha\le r_{i+1}+D_{i+1}\alpha\, ,
	\end{align*}
	using $2t^{-2^{-i}}\le 1$, which holds as $t\ge 2^{2^h}$. The claim follows for $i=h$, since $D_h\le \delta t^h\cdot\frac{t}{t-1}\le 2\delta t^h$.
\end{proof}

It remains to see that choosing $\delta$ small enough does not change the straight line complexity.
In terms of $\beta = t\alpha \in [t^{-1}, t]$, the max central path of the slack variable is
$\Ppath(\beta) + \varepsilon(\beta)$ with
\[
\varepsilon(\beta)\coloneqq q(\beta/t)-\Ppath(\beta)+\frac{\delta t^{h-1}}{1-\delta}\,\beta\, ,\qquad 0\le\varepsilon(\beta)\le\left(2\delta t^h+\frac{\delta t^h}{1-\delta}\right)\frac{\beta}{t}\le\frac{3\delta t^h}{1-\delta}
\]
by \cref{lem::qVersusS}. Recall that we assumed $\delta\in (0,t^{-h-3}]$; together with $t\ge 16$, this implies
\begin{equation}\label{eq:small-delta}
\frac{3\delta t^{h}}{1-\delta} \le \frac{3}{(1-\delta)t}\cdot t^{-2}\le t^{-2}\, ,
\end{equation}
enabling  the application of \Cref{cor::SLCofABGJ}. We are ready to prove \Cref{thm:main}.

\begin{proof}[Proof of \Cref{thm:main}]
	We consider the MDP whose value LP is \labelcref{LP::MDP}.
	By \Cref{cor::SLCofABGJ} applied with the function $\varepsilon$ defined above, the max central path of \eqref{LP::MDPTransformed} has straight line complexity at least $2^{h-4}/(h - \log_2 \eta)$ with respect to $\eta$. Applying \cref{lem::SLCinvariantUnderScalingAffineShift} we obtain the same lower bound for \labelcref{LP::MDP-SingleSupply}. 
	
	Using that \labelcref{LP::MDP-SingleSupply} has straight line complexity at least $2^{h-4}/(h + \log_2(2h+1) - \log_2 \eta)$ with respect to $\eta/(2h+1)$ we apply \cref{lem::initial supplies} and \cref{lem::SLCargumentScaling} and obtain that \labelcref{LP::MDP} has straight line complexity at least $2^{h-4}/(h + \log_2(2h+1) - \log_2 \eta)$ with respect to $\eta$.
\end{proof}

	\section*{Acknowledgments} The authors thank Daniel Dadush, Bento Natura, Zhuan Khye Koh, Neil Olver, and Sophia Heimann for discussions on straight line complexity and on MDPs. 
	~~
	\section*{AI Disclosure}
	The authors noticed in 2024 that, after rescaling the variables in the example in \cite{allamigeon2018log} to obtain the form \eqref{LP::ABGJ}, it becomes very similar to a value LP but with minimization objective, and tried to modify the system to turn it into a value LP. However, they missed the---in hindsight,  simple---modification, and the construction was obtained using Claude. The paper was written by the authors using Claude for proofreading and editing.
	\bibliographystyle{alphaabbrv}
\bibliography{Bibliography}

\end{document}